\documentclass[11pt,a4paper]{article}
\usepackage[T1]{fontenc}
\usepackage{amsmath,amssymb,amsthm}
\usepackage[margin=30mm]{geometry}

\newtheorem{theorem}{Theorem}
\newtheorem{lemma}[theorem]{Lemma}
\newcommand{\HH}{\mathcal H}
\newcommand{\FF}{\mathcal F}
\newcommand{\Fsm}{\mathcal F_{\mathrm{sm}}}
\newcommand{\UU}{\mathcal U}
\newcommand{\BB}{\mathcal B}
\newcommand{\CC}{\mathbb C}
\newcommand{\RR}{\mathbb R}
\newcommand{\one}{\mathbf 1}
\newcommand{\SO}{\mathrm{SO}}
\newcommand{\test}{C_c^\infty}
\newcommand{\ip}[2]{\langle #1,#2\rangle}
\newcommand{\norm}[1]{\lVert #1\rVert}
\DeclareMathOperator{\spanop}{span}
\DeclareMathOperator{\tr}{tr}
\allowdisplaybreaks[1]
\title{Smooth $L^p$-factorization does not imply\\ ordinary $L^p$-factorization for unitary representations}
\author{Xingya Fan}
\date{}

\begin{document}
\maketitle

\begin{abstract}
Ganguly, Kr\"otz and Kuit asked whether a smoothly $L^p$-factorizable
unitary representation must be $L^p$-factorizable. We give a negative
answer for every $1<p<2$. On the fixed group
$\SO_0(1,3)\times\SO_0(1,3)$ we construct, for each $1<v<2$, a cyclic
unitary representation whose ordinary and smooth factorization ranges
are $[1,v)$ and $[1,v]$, respectively. At $v$ the integrated action of
smooth $L^v$-kernels takes the entire Hilbert space continuously into
the smooth vectors. The construction pairs representations with growing
$L^v$-operator norms on the first factor with principal series on the
second. The second Casimir compensates for this growth on smooth kernels,
while a lower bound near the identity rules out the ordinary estimate.
\end{abstract}

\section{Introduction}

Let $\pi$ be a strongly continuous unitary representation of a unimodular
Lie group $H$ on a complex Hilbert space $\HH_\pi$. Fix a Haar measure
on $H$ and write
\[
  \pi(k)x=\int_H k(h)\pi(h)x\,dh, \quad k\in\test(H),
\]
where \(\test(H)\) is  the set of all compactly supported smooth complex valued functions on \(H\).
In what follows, for $1\le p<\infty$, we write
\[
  \norm{f}_p
  :=\left[\int_H |f(h)|^p\,dh\right]^{\frac1p}
\]
for the usual $L^p(H)$-norm with respect to Haar
measure $dh$. 
For $1\le p<\infty$, ordinary $L^p$-factorization means that this action
extends to a continuous bilinear map
\[
  L^p(H)\times\HH_\pi\rightarrow\HH_\pi.
\]
In the smooth version introduced by Ganguly, Kr\"otz and Kuit
\cite[Definition~4.1]{GKK}, the required extension is instead
\begin{equation}\label{eq:GKK}
  L^p(H)^\infty\times\HH_\pi^\infty\rightarrow\HH_\pi^\infty,
\end{equation}
where $L^p(H)^\infty$ is the space of smooth vectors for the left and
right translations of $H\times H$, and both spaces of smooth vectors
carry their usual Fr\'echet topologies.

Ordinary $L^p$-factorization implies smooth $L^p$-factorization.
In  \cite{GKK}, Ganguly, Kr\"otz and Kuit ask
whether the converse holds at the same exponent for unitary
representations. We give a negative answer for every $1<p<2$,
with counterexamples on the fixed group $G$ defined below.
For $x=(x_1,x_1,x_2,x_3)\in\mathbb{R}^4$, we let
\[
  J=\operatorname{diag}(1,-1,-1,-1),\quad
  q(x)=x^{\mathsf T}Jx=x_0^2-x_1^2-x_2^2-x_3^2.
\]
Let $S=\mathrm{SO}_0(1,3)$ be the identity component of the
special orthogonal group preserving $q$. For
$e_0=(1,0,0,0)^{\mathsf T}$, we identify $\mathrm{SO}(3)$ with the
stabilizer of $e_0$ in $S$:
\[
  K=\operatorname{Stab}_S(e_0)
   =\left\{
     \begin{pmatrix}
       1 & 0\\
       0 & A
     \end{pmatrix}:\,
     A\in\mathrm{SO}(3)
   \right\}.
\]
The map $gK\mapsto ge_0$ identifies $S/K$ with real hyperbolic
three-space in the hyperboloid model
\[
  \mathbb H^3
  =\left\{x\in\mathbb R^4: q(x)=1,\ x_0>0\right\}.
\]
We equip $G=S\times S$ with product Haar measure. Since $G=S\times S$, its Lie algebra is
$\mathfrak g=\mathfrak s\oplus\mathfrak s$,
where $\mathfrak s=\mathfrak{so}(1,3)$. Let
$\mathfrak g_{\mathbb C}
=\mathfrak g\otimes_{\mathbb R}\mathbb C$
be its complexification. Let $\Omega$ be the Casimir element of $\mathfrak s_{\mathbb C}$
associated with the invariant bilinear form
$(X,Y)\mapsto \tfrac12\operatorname{tr}(XY)$.
We write $\Omega_2=1\otimes\Omega$ for its image in the universal
enveloping algebra of $\mathfrak g_{\mathbb C}$ under the embedding
of the second factor. Thus $d\pi(\Omega_2)$ denotes the corresponding
second-order differential operator on
$\mathcal H_\pi^\infty$.
We use $\norm{\cdot}$ for both the
Hilbert space norm and the corresponding operator
norm, the distinction being clear from the context.
In particular, for $x,y\in\mathcal H_\pi$, we write
\[
  \norm{\ip{\pi(\cdot)x}{y}}_p
  :=
  \left[
    \int_G |\ip{\pi(g)x}{y}|^p\,dg
  \right]^{\frac1p}.
\]
For a unitary representation $\pi$, let $\FF(\pi)$ and $\Fsm(\pi)$
be the sets of exponents $1\le p<\infty$ for which $\pi$ admits
ordinary and smooth $L^p$-factorization, respectively.
\begin{theorem}\label{thm:main}
For every $1<v<2$, there is a unitary representation $\Pi_v$ of $G$
on a Hilbert space $\HH$ with a smooth $K\times K$-fixed cyclic unit
vector, such that
\begin{equation}\label{eq:ranges}
  \FF(\Pi_v)=[1,v), \quad \Fsm(\Pi_v)=[1,v].
\end{equation}
At the endpoint the integrated action extends to a jointly continuous
bilinear map
\begin{equation}\label{eq:strong}
  L^v(G)^\infty\times\HH\rightarrow\HH^\infty.
\end{equation}
Moreover,for each
  \(x\in\HH^\infty\) and \( y\in\HH\), there is a positive constant $A_v$ such
that
\begin{equation}\label{eq:mixed}
  \norm{\ip{\Pi_v(\cdot)x}{y}}_{w}
  \le A_v\norm{d\Pi_v(\Omega_2)x}\,\norm{y},
\end{equation}
where  $w=v/(v-1)$.
\end{theorem}

The distinction between a single coefficient and the action in
\eqref{eq:GKK} is important. Liang \cite[Proposition~5.1]{Liang}
constructed a cyclic representation of $\mathrm{SL}(2,\RR)$ for which
the diagonal coefficient of a cyclic vector belongs to $L^w$ but the
$L^w$-norms of coefficients of unit vectors are unbounded. Integrability
of one cyclic coefficient does not by itself give the continuity in
\eqref{eq:GKK}. In Theorem~\ref{thm:main}, the estimate
\eqref{eq:mixed} holds for every smooth first vector, and
\eqref{eq:strong} requires no regularity of the input vector at all.

The example is a Hilbert direct sum. Each summand admits ordinary
$L^v$-factorization, but the best constants are unbounded. To obtain
\eqref{eq:strong}, we choose the second factor of each summand so that
the absolute value of its Casimir eigenvalue dominates the corresponding
constant. The difficulty is to do this without making the ordinary
constants bounded. The two estimates in Lemma~\ref{lem:tensor} below
resolve these competing requirements.

\section{Reduction to the endpoint}\label{sec:reduction}

We use inner products linear in the first variable. For $1\le p<\infty$
let $p'$ be the conjugate exponent, with $1'=\infty$. By duality, we have
\begin{equation}\label{eq:duality}
 C_p(\pi):=\sup_{0\ne k\in\test(H)}
     \frac{\norm{\pi(k)}}{\norm{k}_p}
   =\sup_{\norm{x}=\norm{y}=1}\norm{\ip{\pi(\cdot)x}{y}}_{p'}.
\end{equation}
Both sides may be infinite. Indeed, for fixed $x,y$ the norm of the
functional $k\mapsto\ip{\pi(k)x}{y}$ is the $L^{p'}$-norm of the
coefficient whenever the functional is bounded in the $L^p$-norm.
Taking the two suprema in either order gives \eqref{eq:duality}.
Thus $p\in\FF(\pi)$ precisely when $C_p(\pi)<\infty$, and
$1\in\FF(\pi)$ by unitarity.

Write $L(g)k(h)=k(g^{-1}h)$ and $R(g)k(h)=k(hg)$. For a Lie group $H$
with Lie algebra $\mathfrak h$, we let $\mathfrak h_{\CC}=
\mathfrak h\otimes_{\RR}\CC$ be its complexification . The universal
enveloping algebra of $\mathfrak g_{\mathbb C}$ is given by
$\UU_H=\UU(\mathfrak h_{\CC})$. The seminorms on the two spaces of
smooth vectors are
\[
  k\mapsto\norm{dL(D)dR(E)k}_p, \quad
  x\mapsto\norm{d\pi(D)x}, \quad D,E\in\UU_H.
\]
We write $\BB(\HH_\pi)$ for the space of bounded linear operators
on $\HH_\pi$, equipped with the operator norm. If $C_p(\pi)<\infty$, denote the bounded extension of the integrated
representation by $I_\pi:L^p(H)\to\BB(\HH_\pi)$. The identity
$\pi(g)I_\pi(k)=I_\pi(L(g)k)$ holds first on test functions and then
on $L^p(H)$ by density. For $k\in L^p(H)^\infty$ the right-hand side
is smooth in operator norm. Differentiation gives
\begin{equation}\label{eq:covariance}
 d\pi(D)I_\pi(k)x=I_\pi(dL(D)k)x, \quad x\in\HH_\pi,\quad D\in\UU_H.
\end{equation}
In particular, $I_\pi(k)x$ is smooth and its $D$-seminorm is bounded
by $C_p(\pi)\norm{dL(D)k}_p\norm{x}$. This proves
$\FF(\pi)\subseteq\Fsm(\pi)$.

We recall the coefficient estimate needed for the reverse implication
with a strict loss in the exponent. Both $S$ and $G$ are connected
semisimple Lie groups with finite center, hence are Kunze--Stein groups
by Cowling's theorem \cite{Cowling}. For either group $H$, suppose a
dense linear subspace $E\subseteq\HH_\pi$ satisfies
\[
  \ip{\pi(\cdot)x}{y}\in L^b(H),\quad  x,y\in E
\]
for some $2\le b<\infty$. Then
\begin{equation}\label{eq:SW}
  C_p(\pi)<\infty \quad\text{if } 1<p<2\ \text{ and }\ b<p'.
\end{equation}
Indeed, boundedness of coefficients gives the same hypothesis with
$b+\varepsilon$ for every $\varepsilon>0$. The theorem of Samei and
Wiersma \cite[Theorem~5.3]{SW}, in the form stated in
\cite[Theorem~2.4]{Liang}, implies that all coefficients belong to
$L^{b+\varepsilon}(H)$ for every $\varepsilon>0$. Take
$\varepsilon=p'-b$. For $\norm{k}_p\le1$ the operators $\pi(k)$,
$k\in\test(H)$, are now weakly bounded by H\"older's inequality; two
applications of uniform boundedness give \eqref{eq:SW}.

\begin{lemma}\label{lem:loss}
Let $H=S$ or $G$. If $1<a<\infty$ and $a\in\Fsm(\pi)$, then
$[1,\min\{a,2\})\subseteq\FF(\pi)$.
\end{lemma}

\begin{proof}
Fix $\varphi,\psi\in\test(H)$ and set
$\varphi^\sharp(h)=\overline{\varphi(h^{-1})}$, so that
$\pi(\varphi^\sharp)=\pi(\varphi)^*$. For $k\in\test(H)$, by differentiation
of the outer convolution factors and Young's inequality, we obtain 
\begin{equation}\label{eq:mollify}
 \norm{dL(D)dR(E)(\varphi^\sharp*k*\psi)}_a
 \le\norm{dL(D)\varphi^\sharp}_1\norm{k}_a\norm{dR(E)\psi}_1.
\end{equation}
For fixed $x,y\in\HH_\pi^\infty$, continuity of \eqref{eq:GKK} at $a$
and \eqref{eq:mollify} therefore imply
\[
 \left|\ip{\pi(k)\pi(\psi)x}{\pi(\varphi)y}\right|
 =\left|\ip{\pi(\varphi^\sharp*k*\psi)x}{y}\right|
 \le M_{\varphi,\psi,x,y}\norm{k}_a.
\]
Let
\[
  E_0=\spanop\{\pi(\psi)x:\psi\in\test(H),\ x\in\HH_\pi^\infty\}.
\]
By $L^a$--$L^{a'}$ duality, the preceding estimate shows that the
matrix coefficients of the generating vectors lie in $L^{a'}(H)$.
By sesquilinearity, the same holds for $\ip{\pi(\cdot)u}{v}$
for all $u,v\in E_0$. This space is dense, namely, smooth vectors are dense
and a smooth approximate identity recovers each such vector in norm.
For $1<p<\min\{a,2\}$, we have $p'>\max\{a',2\}$. Since coefficients
are bounded, \eqref{eq:SW} applies with $b=\max\{a',2\}$.
\end{proof}

Thus, to prove \eqref{eq:ranges}, it suffices to construct a representation
with $v\in\Fsm(\Pi_v)$ and $C_v(\Pi_v)=\infty$. The lemma gives all
smaller exponents, and smooth factorization at any larger exponent would
force ordinary factorization at $v$.

\section{The two factors of the construction}\label{sec:factors}

Fix $1<v<2$ and $w=v'>2$ for the rest of the paper. Identify $S/K$
with real hyperbolic three-space of curvature $-1$. Let $o$ be the
base point and $t(g)=d(o,go)$. For a nonnegative radial function,
the integration formula is
\begin{equation}\label{eq:radial}
  \int_S f(t(g))\,dg=c_S\int_0^\infty f(t)\sinh^2t\,dt,
\end{equation}
where $c_S>0$ depends only on Haar measure.

\subsection{The first factor: unbounded ordinary constants}

\begin{lemma}\label{lem:first}
There are unitary representations $\rho_j$ of $S$ with smooth $K$-fixed
cyclic unit vectors $e_j$ such that the numbers $C_j=C_v(\rho_j)$
are finite, strictly increasing, and tend to infinity.
\end{lemma}

\begin{proof}
For $\alpha>0$, we first realize
$m_\alpha(g)=(\cosh t(g))^{-\alpha}$ as a cyclic coefficient.
In the hyperboloid model, we  write $x=(x_0,x')$ with
$x_0^2-|x'|^2=1$, $x_0>0$ and set $u_x=x'/x_0$. Then $|u_x|<1$ and
\begin{align*}
 (\cosh d(x,y))^{-\alpha}= (x_0y_0)^{-\alpha}(1-u_x\cdot u_y)^{-\alpha}= (x_0y_0)^{-\alpha}\sum_{n=0}^\infty c_n(u_x\cdot u_y)^n,
 \quad c_n=\frac{(\alpha)_n}{n!},
\end{align*}
where $(\alpha)_0=1$ and $(\alpha)_n=\alpha(\alpha+1)\cdots(\alpha+n-1)$.
This is the Gram kernel of the unit vectors
\[
  e_x=x_0^{-\alpha}\bigoplus_{n\ge0}\sqrt{c_n}\,u_x^{\otimes n}
  \quad\text{in}\quad \bigoplus_{n\ge0}(\CC^3)^{\otimes n},
\]
with zeroth tensor power $\CC$. Invariance of the kernel defines a
unitary action $\rho_\alpha(g)e_x=e_{gx}$ on their closed linear span.
Note that the map $x\mapsto e_x$ is smooth. Indeed, in the ball coordinate $u$,
on $|u|\le r<1$ a derivative of order $m$ of $u^{\otimes n}$ vanishes
for $n<m$ and has norm at most $n^m r^{n-m}$ for $n\ge m$ and $n\ge1$.
The constant term is harmless, and $c_{n+1}/c_n\to1$ ensures local
uniform square summability after multiplication by $\sqrt{c_n}$. The
prefactor $x_0^{-\alpha}$ is smooth. This also gives strong continuity
of the action, first on the span and then by unitarity. Transitivity
makes $e_o$ cyclic and $e_o$ is $K$-fixed with coefficient $m_\alpha$.

By \eqref{eq:radial}, for $1\le b<\infty$, we have
\begin{equation}\label{eq:threshold}
  m_\alpha\in L^b(S)\quad\Longleftrightarrow\quad \alpha b>2.
\end{equation}
If $\alpha>2/w$, choose $\max\{2,2/\alpha\}<b<w$. Coefficients on
the span of the orbit of $e_o$ are finite sums of two-sided translates
of $m_\alpha$. From \eqref{eq:SW} and \eqref{eq:duality}, it follows that
$\norm{m_\alpha}_w\le C_v(\rho_\alpha)<\infty.$
As $\alpha\downarrow2/w$, the left side tends to infinity by monotone
convergence and \eqref{eq:threshold}. Choosing a subsequence, we obtain
$\rho_j=\rho_{\alpha_j}$ and $e_j=e_o$ in the respective spaces with
$1\le C_1<C_2<\cdots$ and $C_j\to\infty$.
\end{proof}

\subsection{The second factor: the Casimir and a coefficient lower bound}

Let $\mu$ be rotation-invariant probability measure on the boundary
$\mathbb S^2$ of hyperbolic three-space. Write $J_g=d(g_*\mu)/d\mu$.
For $R\ge0$, the unitary principal series acts on $L^2(\mathbb S^2,\mu)$
by
\begin{equation}\label{eq:principal}
  [\sigma_R(g)F](\omega)=J_g(\omega)^{\frac{1+iR}2}F(g^{-1}\omega).
\end{equation}
The Radon--Nikodym cocycle gives the representation law, and the real
part of the exponent gives unitarity. The boundary action and its
Jacobian are smooth, so smooth functions are smooth vectors, in
particular the constant unit vector $\one$. Write $\sigma_R^\circ$
for the restriction to the closed cyclic subspace generated by $\one$.

In coordinates indexed by $0,1,2,3$, let $E_{ij}$ denote the matrix
units and put $B_i=E_{0i}+E_{i0}$ and $M_{ij}=E_{ij}-E_{ji}$ for
spatial indices. We use the Casimir for the invariant form
$(X,Y)\mapsto\tfrac12\tr(XY)$:
\begin{equation}\label{eq:casimir}
  \Omega=\sum_{i=1}^3 B_i^2-\sum_{1\le i<j\le3}M_{ij}^2.
\end{equation}
Write $a_t=\exp(tB_3)$, so $t(a_t)=|t|$. On the boundary the third
coordinate $u$ transforms under $a_t^{-1}$ to
$(u\cosh t-\sinh t)/(\cosh t-u\sinh t)$, while leaving the angular coordinate unchanged.
Differentiation gives $J_{a_t}(\omega)=(\cosh t-\omega_3\sinh t)^{-2}$.
The $K$-bi-invariant coefficient $b_R(g)=\ip{\sigma_R(g)\one}{\one}$
is therefore given by
\begin{equation}\label{eq:spherical}
  b_R(a_t)=\frac12\int_{-1}^1(\cosh t-u\sinh t)^{-1-iR}\,du
          =\frac{\sin(Rt)}{R\sinh t},
\end{equation}
with continuous values at $t=0$ and $R=0$.

Two consequences of this formula will be used. 
\begin{itemize}
\item[\rm(i)] For $R\ge1$ and
$0\le t\le(2R)^{-1}$, both $\sin(Rt)/(Rt)$ and $t/\sinh t$ are
bounded below by positive absolute constants. By \eqref{eq:radial}, we see that
\begin{equation}\label{eq:local}
  \norm{b_R}_w\ge c_v R^{-\frac3w} 
\end{equation}
for some $c_v>0$, since the radial volume of this interval is at least
a constant times $R^{-3}$, where \(R\ge1\).
\item[\rm(ii)] On the smooth vectors of the cyclic subspace, we have
\begin{equation}\label{eq:eigen}
  d\sigma_R^\circ(\Omega)=-(1+R^2)I.
\end{equation}
Indeed, $d\sigma_R(\Omega)\one$ is $K$-fixed by centrality, hence
constant. The rotations annihilate $\one$ and the three boosts are
$K$-conjugate. Thus the scalar is
\[
  \ip{d\sigma_R(\Omega)\one}{\one}
  =3\left.\frac{d^2}{dt^2}b_R(a_t)\right|_{t=0}=-(1+R^2),
\]
using \eqref{eq:spherical}. Centrality gives the same identity on the
span of the orbit of $\one$. Since $d\sigma_R(\Omega)$ is symmetric
on smooth vectors, pairing with this dense span proves \eqref{eq:eigen}
for every smooth vector in the cyclic subspace.
\end{itemize}
\subsection{The ordinary norm on the tensor product}
\begin{lemma}\label{lem:tensor}
For every unitary representation
$\rho$ of $S$ with $C_v(\rho)<\infty$ and every $R\ge1$, there are $c_v,A_v>0$ such that
\begin{equation*}%\label{eq:tensor}
 c_v R^{-\frac3w} C_v(\rho)
 \le C_v(\rho\boxtimes\sigma_R^\circ)
 \le A_v C_v(\rho),
\end{equation*}
where \(\boxtimes\) denotes the external tensor product of $\rho$ and $\sigma_R^\circ$.
\end{lemma}

\begin{proof}
Take coefficients between $x\otimes\one$ and $y\otimes\one$ for unit
vectors $x,y\in\HH_\rho$. Their $L^w(G)$-norms are
$\norm{\ip{\rho(\cdot)x}{y}}_w\norm{b_R}_w$. Taking the supremum and
using \eqref{eq:duality} and \eqref{eq:local} proves the lower bound.
For the upper bound work on the full boundary space. The representation
$U=\sigma_0$ preserves nonnegative functions. For bounded $F_1,F_2$,
\[
  |\ip{U(h)F_1}{F_2}|\le\norm{F_1}_\infty\norm{F_2}_\infty b_0(h).
\]
Since $b_0(a_t)=t/\sinh t$, formula \eqref{eq:radial} gives
$b_0\in L^b(S)$ for every $b>2$. Bounded functions are dense in
$L^2(\mathbb S^2,\mu)$, so \eqref{eq:SW} with $2<b<w$ gives
$A_v:=C_v(U)<\infty$.
Realize $\rho\boxtimes\sigma_R$ on $L^2(\mathbb S^2,\mu;\HH_\rho)$.
For $k\in\test(G)$ set $k_h(g)=k(g,h)$ and $f(h)=\norm{k_h}_v$.
Then $f\in C_c(S)$ and $\norm{f}_v=\norm{k}_v$. For a continuous
finite rank vector valued function $F$, write $F_0(\omega)=\norm{F(\omega)}$.
Integration in the first group variable and \eqref{eq:principal} give
\begin{align*}
 \norm{[(\rho\boxtimes\sigma_R)(k)F](\omega)}
 \le \int_S J_h(\omega)^{\frac12}\norm{\rho(k_h)} F_0(h^{-1}\omega)\,dh\le C_v(\rho)\,[U(f)F_0](\omega).
\end{align*}
The bound for $U(f)$ holds for $f\in C_c(S)$ by simultaneous
approximation in $L^1$ and $L^v$ by test functions. Taking $L^2$-norms
now gives $A_v C_v(\rho)\norm{k}_v\norm{F}_2$. Density and restriction
to the cyclic subspace of the second factor finish the proof.
\end{proof}

\section{Proof of  Main Theorem}
We now return to the proof of  Theorem~\ref{thm:main}.
\begin{proof}
Take the representations $\rho_j$ of Lemma~\ref{lem:first}. Define
\begin{equation}\label{eq:choice}
  C_j=C_v(\rho_j), \quad R_j=\sqrt{C_j}, \quad
  \Pi_j=\rho_j\boxtimes\sigma_{R_j}^\circ, \quad
  \Pi_v=\bigoplus_{j\ge1}\Pi_j.
\end{equation}
Write $\HH_j$ for the space of $\Pi_j$ and $\HH=\bigoplus_j\HH_j$.
The direct sum is strongly continuous by approximation by finite sums.

\textbf{Step 1. Failure of the ordinary estimate.}
The constants $C_j$ belong to the first factors. For the full summands,
Lemma~\ref{lem:tensor} and \eqref{eq:choice} give
\begin{equation}\label{eq:blocks}
  c_v C_j^{\,1-\frac3{2w}}\le C_v(\Pi_j)\le A_v C_j.
\end{equation}
Since $w>2$, the exponent on the left is positive. The norm of a
block diagonal operator is the supremum of the block norms, so
\[
  C_v(\Pi_v)=\sup_j C_v(\Pi_j)=\infty.
\]

\textbf{Step 2. The smooth extension.}
Let $\Omega_2$ be the image of \eqref{eq:casimir} in the second factor
of $\UU_G$. On $\HH_j^\infty$, we have
\begin{equation}\label{eq:blockscalar}
 d\Pi_j(\Omega_2)=-(1+R_j^2)I.
\end{equation}
This follows from \eqref{eq:eigen} by taking partial inner products
against arbitrary vectors in the first factor: these bounded maps
intertwine the second action and hence its derivatives on smooth vectors.
By the upper bound in \eqref{eq:blocks}, each $\Pi_j$ has a bounded
integrated extension $I_j:L^v(G)\to\BB(\HH_j)$. If $k\in L^v(G)^\infty$,
then $dL(\Omega_2)k\in L^v(G)$ and \eqref{eq:covariance} shows that
$I_j(k)$ maps every input vector to a smooth vector. Combining
\eqref{eq:covariance} with \eqref{eq:blockscalar} yields
\[
  I_j(dL(\Omega_2)k)=-(1+R_j^2)I_j(k).
\]
It is here that the choice $R_j^2=C_j$ gives a uniform estimate:
\begin{equation*}%\label{eq:uniform}
  \norm{I_j(k)}\le\frac{A_v C_j}{1+R_j^2}\norm{dL(\Omega_2)k}_v
            \le A_v\norm{dL(\Omega_2)k}_v.
\end{equation*}
Thus, $T(k)=\bigoplus_j I_j(k)$ defines a continuous linear map
from $L^v(G)^\infty$ to $\BB(\HH)$ and agrees with $\Pi_v(k)$ on test
functions. The block identities give
$\Pi_v(g)T(k)=T(L(g)k)$. The orbit $g\mapsto L(g)k$ is smooth in the
smooth-vector topology: its derivatives are translates of derivatives
of $k$, with conjugation of the left derivatives by the adjoint action.
We can therefore differentiate after applying the continuous map $T$.
For every $D\in\UU_G$ and $x\in\HH$ we obtain
\begin{align*}
  d\Pi_v(D)T(k)x=T(dL(D)k)x,\quad
  \norm{d\Pi_v(D)T(k)x}\le A_v\norm{dL(\Omega_2D)k}_v\norm{x}.
\end{align*}
These seminorm estimates prove the joint continuity in \eqref{eq:strong},
and hence smooth $L^v$-factorization.

\textbf{Step 3.  Coefficients with a smooth first vector.}
For $x=(x_j)\in\HH^\infty$, the coordinate projections intertwine
derivatives. Thus for $k\in\test(G)$, \eqref{eq:blocks} gives
\begin{align*}
  \norm{\Pi_v(k)x}^2
\le A_v^2\norm{k}_v^2\sum_j C_j^2\norm{x_j}^2\le A_v^2\norm{k}_v^2\sum_j(1+R_j^2)^2\norm{x_j}^2
   = A_v^2\norm{k}_v^2\norm{d\Pi_v(\Omega_2)x}^2.
\end{align*}
Pairing with $y\in\HH$ and applying $L^v$-duality proves \eqref{eq:mixed}.

\textbf{Step 4.  A smooth cyclic vector.}
In each block $u_j=e_j\otimes\one$ is smooth, $K\times K$-fixed and
cyclic, since the two group factors act independently. Regard $u_j$ as
a vector supported in the $j$th block. Choose increasing seminorms
$Q_1\le Q_2\le\cdots$ defining the topology of $\HH^\infty$ and
dominating the Hilbert norm. Let
\[
  t_j=\frac{2^{-j}}{1+Q_j(u_j)}, \quad
  \eta=\sum_{j\ge1}t_j u_j, \quad \xi=\frac{\eta}{\norm{\eta}}.
\]
For fixed $m$ and $j\ge m$ one has $Q_m(t_j u_j)\le2^{-j}$. By
completeness the series converges in $\HH^\infty$ to a nonzero
$K\times K$-fixed vector.
Let $P$ be the orthogonal projection onto the closed cyclic subspace
of $\xi$. Unitarity implies that $P$ commutes with $\Pi_v(G)$, so it
preserves smooth vectors and commutes there with $d\Pi_v(\Omega_2)$.
For $z\in\HH_j^\infty$, taking the $i$th component and using
\eqref{eq:blockscalar} gives
$(R_i^2-R_j^2)(Pz)_i=0.$
The $R_j$ are distinct. By density $P$ therefore preserves each block.
Since $P\eta=\eta$ and every $t_j$ is nonzero, it follows that $Pu_j=u_j$ for all $j$.
Cyclicity in each block gives $P=I$.

\textbf{Step 5. The exact ranges.}
We have proved $v\in\Fsm(\Pi_v)\setminus\FF(\Pi_v)$.
Lemma~\ref{lem:loss} at $a=v$ gives $[1,v)\subseteq\FF(\Pi_v)$.
If some $a>v$ belonged to $\Fsm(\Pi_v)$, the same lemma would imply
$v\in\FF(\Pi_v)$ because $v<\min\{a,2\}$. This is impossible.
Together with $\FF(\Pi_v)\subseteq\Fsm(\Pi_v)$, this proves
\eqref{eq:ranges}.
\end{proof}
\section*{Declaration on the use of AI}
The author used GPT-6.3 Astra (OpenAI) in chat mode to assist in developing the proofs and deriving the estimates. The author then reorganized and rewrote the manuscript to clarify the structure of the construction and present the arguments so that readers can follow and verify them step by step. The author takes full responsibility for the content of this work.

\bigskip
\noindent Xingya Fan\\
College of Mathematics and System Sciences, Xinjiang University\\
Urumqi 830017, China

\smallskip
\noindent\textit{E-mail addresses}\\
\texttt{fanxingya@xju.edu.cn}\ (X. Fan)\\
\end{document}